\documentclass[11pt]{amsart}
\usepackage{amsmath,amssymb,booktabs,longtable,hyperref}
\usepackage{graphicx,xcolor,tikz,enumitem,array}
\usepackage[margin=1in]{geometry}
\usetikzlibrary{positioning,arrows.meta,fit,calc,shapes.geometric}
\hypersetup{pdftitle={Exact Weyl--Heisenberg SICs from ghost-guided algebraic reconstruction},pdfauthor={Balakrishnan Varadarajan},hidelinks}
\allowdisplaybreaks
\newcommand{\Q}{\mathbb Q}
\newcommand{\Z}{\mathbb Z}
\newcommand{\C}{\mathbb C}
\newcommand{\F}{\mathbb F}
\newcommand{\tr}{\operatorname{tr}}
\newtheorem{theorem}{Theorem}
\newtheorem{lemma}[theorem]{Lemma}
\theoremstyle{remark}

\setlist{itemsep=2pt,topsep=3pt}

\title[Exact Weyl--Heisenberg SICs]{Exact Weyl--Heisenberg SICs from ghost-guided algebraic reconstruction}
\author{Balakrishnan Varadarajan}
\address{Meta}
\email{balakv@meta.com}
\begin{document}
\begin{abstract}
We give explicit Weyl--Heisenberg covariant symmetric informationally
complete measurements (SICs) in dimensions $59$, $71$, $83$, and $89$.
We found candidates using the Appleby--Flammia--Kopp ghost formula, then
constructed exact coefficients in small-degree algebraic coordinates.
To prove the projector and overlap identities, we combine arithmetic
modulo a split prime power with a bound on an algebraic integer norm.
The proof does not depend on the accuracy of the search, the Stark
conjectures, or the abstract existence argument of Radchenko and Wheeler.
We do not claim first existence or an exact identification with the
analytic ghosts. The $d=5$ example prints the entire certificate; for
the four larger dimensions we specify the format and verification of
the accompanying integer arrays.
\end{abstract}
\maketitle

\section{Introduction}
\begin{figure}[t]
\centering
\begin{tikzpicture}[
  font=\footnotesize,
  box/.style={draw, rounded corners=2pt, align=center, text width=5.0cm, inner sep=3pt, minimum height=0.95cm},
  loc/.style={box, fill=orange!10, draw=orange!60!black},
  prf/.style={box, fill=green!10, draw=green!50!black, thick},
  num/.style={box, fill=gray!10, draw=gray!60, dashed, text width=11.6cm},
  arr/.style={-{Stealth[length=2mm]}, thick},
  lab/.style={font=\scriptsize\bfseries, align=center}]
\node[loc] (g) at (0,0) {\textbf{1. Analytic ghost.} AFK formula (Shintani--Faddeev cocycle): real overlaps $\nu_p$, $\sim$22 digits};
\node[loc, below=0.35cm of g] (n) {\textbf{2. Newton.} Complexified projector equations, precision doubling to 3200--6000 digits};
\node[loc, below=0.35cm of n] (l) {\textbf{3. Integer relations.} LLL lattice over $H$: exact $R,T\in\mathcal O_H[X]$};
\node[loc, below=0.35cm of l] (s) {\textbf{4. SIC side.} Read $\sqrt\Delta$ as negative; roots of $R$ ordered by $T/R'$; numerical fiducial};
\node[loc, below=0.35cm of s] (p) {\textbf{5. Small coordinates.} Split-prime periods + interpolation propose $h$, $P_i$, $A$};
\node[prf] (c) at (6.6,0 |- p) {\textbf{6. Exact certificate.} Integer arrays: $h$, $P_i$, $\delta_i$, $S_i$, $A$; labels $G,\lambda$; seed};
\node[prf] (v) at (6.6,0 |- l) {\textbf{7. Split-prime proof.} Symbolic checks over $H$; bound $U$; all fibres mod $\ell^m$; Lemma~\ref{l:norm}};
\node[prf] (t) at (6.6,0 |- n) {\textbf{Theorem~\ref{t:main}.} Exact WH SICs in $d=59,71,83,89$};
\draw[arr] (g)--(n); \draw[arr] (n)--(l); \draw[arr] (l)--(s); \draw[arr] (s)--(p);
\draw[arr] (p)--(c);
\draw[arr] (c)--(v); \draw[arr] (v)--(t);
\node[num, below=0.55cm of $(p.south)!0.5!(c.south)$] (a) {\textbf{Cross-checks, not part of the proof (Section~\ref{s:numerics}).} Arb ball arithmetic on all $d^2-1$ overlaps of the fiducial rebuilt from $R,T$; exact coordinates vs.\ roots of $R$ agree to $1.4\times10^{-345}$};
\draw[-{Stealth[length=2mm]}, dashed, gray] (c.south) -- (c.south |- a.north);
\node[lab, orange!60!black, above=0.1cm of g] {LOCATE --- heuristic search (Section~\ref{s:data})\\ nothing in this column is a proof};
\node[lab, green!40!black] at (6.6,0 |- g) {PROVE (Sections~\ref{s:equations}, \ref{s:exact})\\ starts from the certificate};
\draw[gray, densely dashed] ($(g.north east)!0.5!(t.north west)+(0,0.9)$) -- ($(p.south east)!0.5!(c.south west)+(0,-0.25)$);
\end{tikzpicture}
\caption{From a candidate to a certificate. Orange steps find a
candidate and choose algebraic coordinates. Green steps check the
identities using the certificate and a decimal locator for the root
tuple. The grey box records a separate numerical comparison.}
\label{fig:pipeline}
\end{figure}
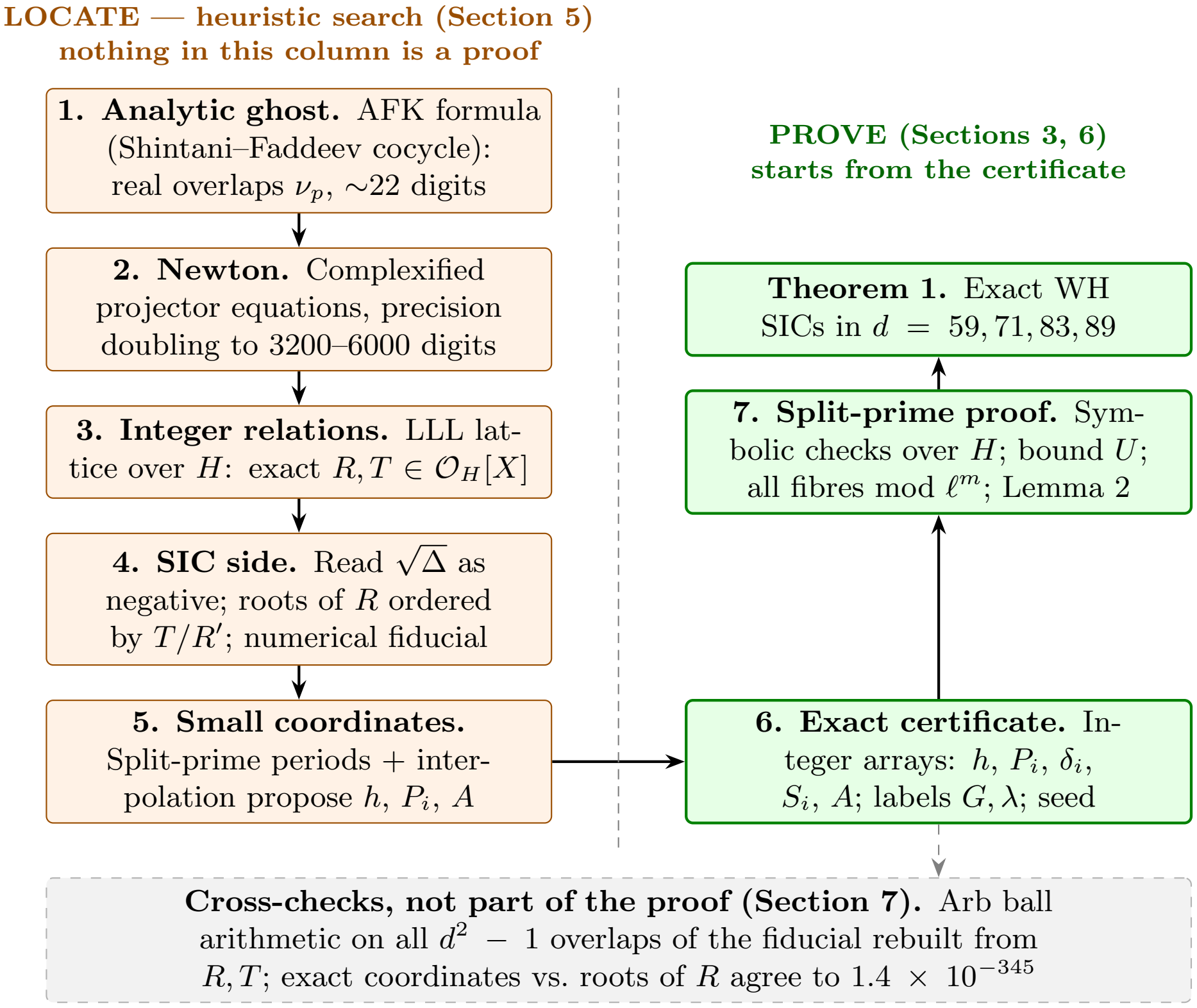

A ghost gives a numerical starting point, not a SIC measurement.
The search below uses it to find a candidate that can be expressed
algebraically. The proof starts later, from those algebraic data:
it checks the identities without rerunning the ghost calculation,
Newton iteration, or integer-relation search. Figure~\ref{fig:pipeline}
shows the boundary. Section~\ref{s:example} works through both parts
in dimension $5$.

A symmetric informationally complete positive operator-valued measure (SIC-POVM) in $\C^d$ consists of $d^2$ equally weighted rank-one projectors whose pairwise Hilbert--Schmidt inner products are $1/(d+1)$ for distinct projectors. Zauner conjectured the existence of Weyl--Heisenberg (WH) covariant SICs in all dimensions, with a distinguished order-three symmetry \cite{Zauner,Renes}. Bengtsson and Grassl report exact solutions in every dimension up to $57$ \cite{BG}; the exact database of Flammia \cite{Catalogue} covers earlier constructions, and numerical solutions in the dimensions considered here appear in Scott's extension \cite{Scott} of the Scott--Grassl list \cite{SG}. Exact constructions are also known in many larger dimensions, notably of the forms $n^2+3=p$ and $n^2+3=4p$ for primes $p$ \cite{ABGHM,BGM}. The dimensions in our theorem are odd primes congruent to $2$ modulo $3$. To our knowledge, no exact solution in any of these four dimensions had previously been published. An abstract proof that WH SICs exist in every dimension has, however, recently been given in a preprint of Radchenko and Wheeler \cite{RWrecip} (see also \cite{LO}); our results are therefore explicit, exactly certified constructions that confirm existence concretely in these dimensions, not first existence results.

Appleby, Flammia, McConnell, and Yard related SICs in dimension $d$ to ray class fields of the real quadratic field $\Q(\sqrt{(d+1)(d-3)})$ \cite{AFMY}. Kopp connected SIC overlaps in these prime dimensions to Stark units in real-quadratic ray class fields \cite{Kopp}. Appleby, Flammia, and Kopp (AFK) proposed an analytic construction using Shintani--Faddeev cocycle values and proved that it yields SICs, assuming the order-one abelian Stark conjecture for real quadratic fields and a twisted convolution identity \cite{AFK}. Radchenko and Wheeler proved, using finite quantum dilogarithms, that the relevant real-quadratic Stark--Shintani invariants are algebraic and established the rank-one twisted convolution identity; AFK extended this identity to all admissible tuples, so ghost SICs exist unconditionally \cite{RW,AFKTCI}. In a subsequent preprint, Radchenko and Wheeler prove that these invariants are algebraic units with the predicted Galois action and establish the corresponding reciprocity laws \cite{RWrecip}. Combined with the AFK argument and the twisted convolution identity, this supplies the passage from ghosts to Hermitian SICs, and the preprint deduces the existence assertion of Zauner's conjecture in every dimension; Loo and Oggier describe it as a proof of Zauner's conjecture \cite{LO}. For a place-law formulation of the ghost-to-SIC step, see Khodaiemehr \cite{Khod}.

Our theorem is independent of these arguments. We use the analytic construction only to locate candidates, and our proof checks finite-dimensional algebraic identities directly, so the SIC property of each explicit fiducial can be checked from its certificate alone. We do not assert that the recognized polynomials are minimal polynomials of the analytic cocycle values, or that the entire conjectural ray class description holds. In particular, that the SICs constructed here are Galois conjugate to the AFK ghost SICs is supported only by the numerical agreement used to find them; this identification is not proved.

\begin{theorem}\label{t:main}
For each $d\in\{59,71,83,89\}$, the fiducial line given by the algebraic recipe below and the accompanying coefficient certificate generates a Weyl--Heisenberg covariant SIC-POVM; all SIC identities hold exactly.
\end{theorem}

\subsection*{What we verify}\leavevmode\par\nobreak\smallskip\noindent
\begin{tabular}{@{}>{\raggedright\arraybackslash}p{0.18\textwidth}>{\raggedright\arraybackslash}p{0.76\textwidth}@{}}
\toprule
\textbf{Exact proof} & The four coefficient certificates give SICs. The verifier uses integer arrays for the coefficients and a decimal locator to select an isolated root tuple. It checks algebraic identities and Hermiticity (Sections~\ref{s:equations} and~\ref{s:exact}).\\
\midrule
\textbf{Separate checks} & Arb bounds the residuals of the $R,T$ reconstruction and the difference from the ordered certificate values (Section~\ref{s:numerics}). PARI/GP checks the Hilbert class field descriptions. Neither calculation is needed for the SIC identities.\\
\midrule
\textbf{Not proved here} & We do not identify the analytic ghosts with our algebraic candidates, determine minimal fields for the fiducials, or prove the full ray class description. We do not claim first existence \cite{RWrecip} or new numerical solutions \cite{Scott}.\\
\bottomrule
\end{tabular}

\subsection*{How the paper is organised}
Read Sections~\ref{s:background} and~\ref{s:equations} for the overlap
notation and the three identities to check. Section~\ref{s:example}
then gives a complete small certificate. The search and exact proof
for the four larger dimensions are in Sections~\ref{s:data}
and~\ref{s:exact}; Section~\ref{s:verify} gives the replay commands.

\section{Background and notation}\label{s:background}
The variables in the certificate describe how one vector overlaps
its displaced copies. We first define those copies and the equations
for a SIC. Two features make the certificates smaller: a repeating
ordering of the overlaps and a low-degree coefficient field.

\subsection{The SIC condition}
\begin{figure}[t]
\centering
\includegraphics[width=\textwidth]{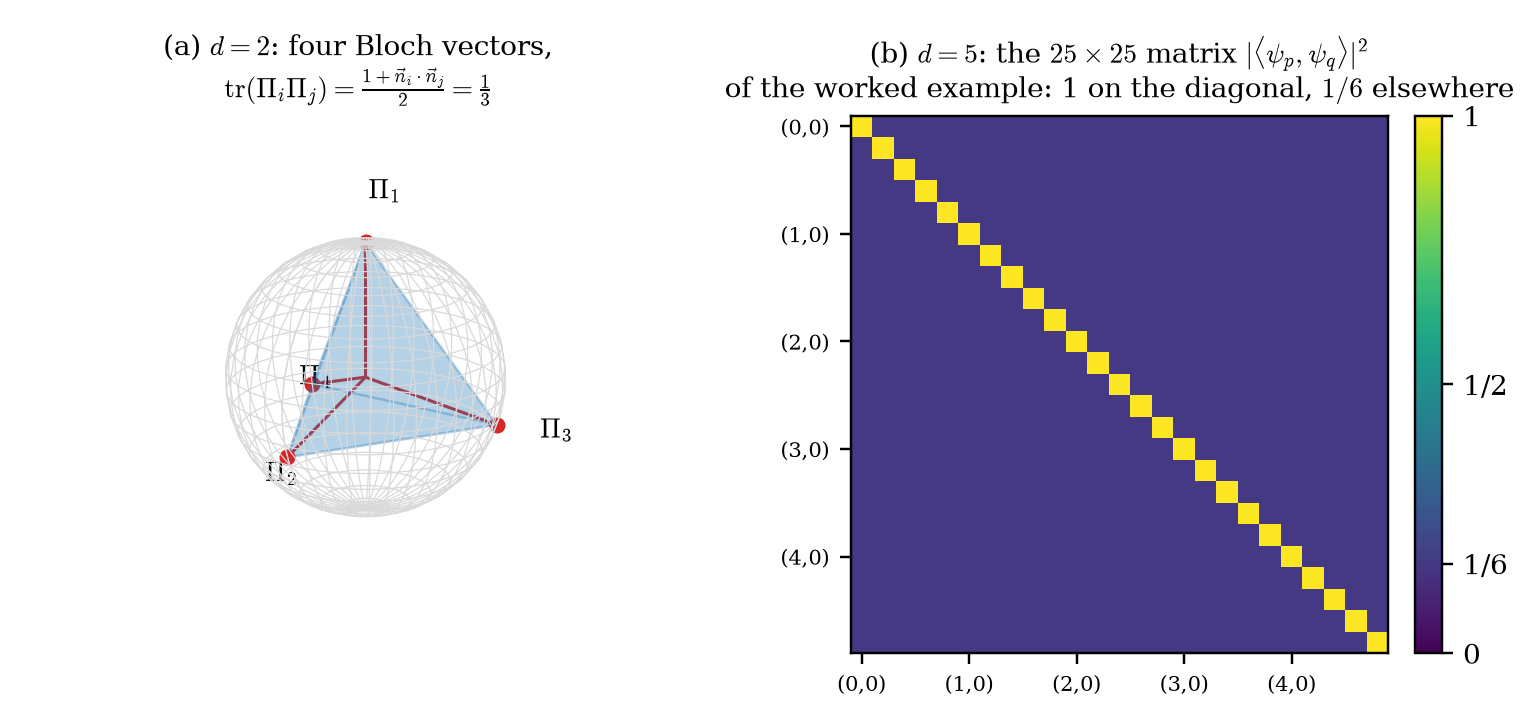}
\caption{Squared overlaps in two dimensions and in five. (a) The
four qubit projectors form a tetrahedron on the Bloch sphere.
(b) The $25$ displacements of the $d=5$ fiducial give a matrix with
ones on the diagonal and $1/6$ off it. The image uses numerical
values; Section~\ref{s:example} proves the exact statement.}
\label{fig:sic}
\end{figure}

The vectors of a SIC are unit vectors $\psi_1,\dots,\psi_{d^2}$ in
$\C^d$. The squared inner product of any two different vectors is the
same:
\[
|\langle\psi_i,\psi_j\rangle|^2=\frac{1}{d+1}\qquad(i\neq j).
\]
In projector language the condition is
$\tr(\Pi_i\Pi_j)=1/(d+1)$ for $i\ne j$, with
$\Pi_i=\psi_i\psi_i^*$. The two panels of Figure~\ref{fig:sic} show
this in different ways. The $d=2$ projectors form a tetrahedron on
the Bloch sphere; for the $d=5$ example the panel shows the matrix of
squared overlaps for the $25$ vectors.

\subsection{Weyl--Heisenberg covariance}
One unit vector $\psi$ generates the whole configuration: apply the $d^2$ displacement operators $D_p$, indexed by $p\in V=\F_d^2$. A displacement is a product of a cyclic shift and a clock operator, with the phase convention in Section~\ref{s:equations}. The modulus of $\langle D_p\psi,D_q\psi\rangle$ depends only on $q-p$: the inner product itself can differ by a phase. Thus we need just the $d^2-1$ nonzero-displacement overlap conditions on $\psi$.

We use the rank-one projector $\Pi=\psi\psi^*$ rather than a vector
with a fixed phase. In the displacement basis the coefficients
$z_q$ are scaled conjugate overlaps. We take $z_0=J=d+1$; a SIC has
$|z_q|^2=J$ at every nonzero label. Section~\ref{s:equations} gives
the identities that turn such coefficients into a projector.

\subsection{The labelling orbit}\label{ss:orbit}
The labelling matrix $G$ has a single orbit of length $d^2-1$ on $V\setminus\{0\}$. In the certificates, the overlaps repeat every $N=(d^2-1)/3$ steps along that orbit, so a sequence of $N$ values supplies all the labels for nonzero displacements. This is the period associated with Zauner's order-three symmetry. Figure~\ref{fig:orbit}a shows the $24$ labels and $8$ positions of the repeating sequence for $d=5$. The matrix used in the proof is $M=\operatorname{diag}(1,\lambda)G\operatorname{diag}(1,\lambda)^{-1}$; the parameter $\lambda$ aligns this labelling with the displacement convention.

\subsection{Ghost SICs, and why they help}
\begin{figure}[t]
\centering
\includegraphics[width=\textwidth]{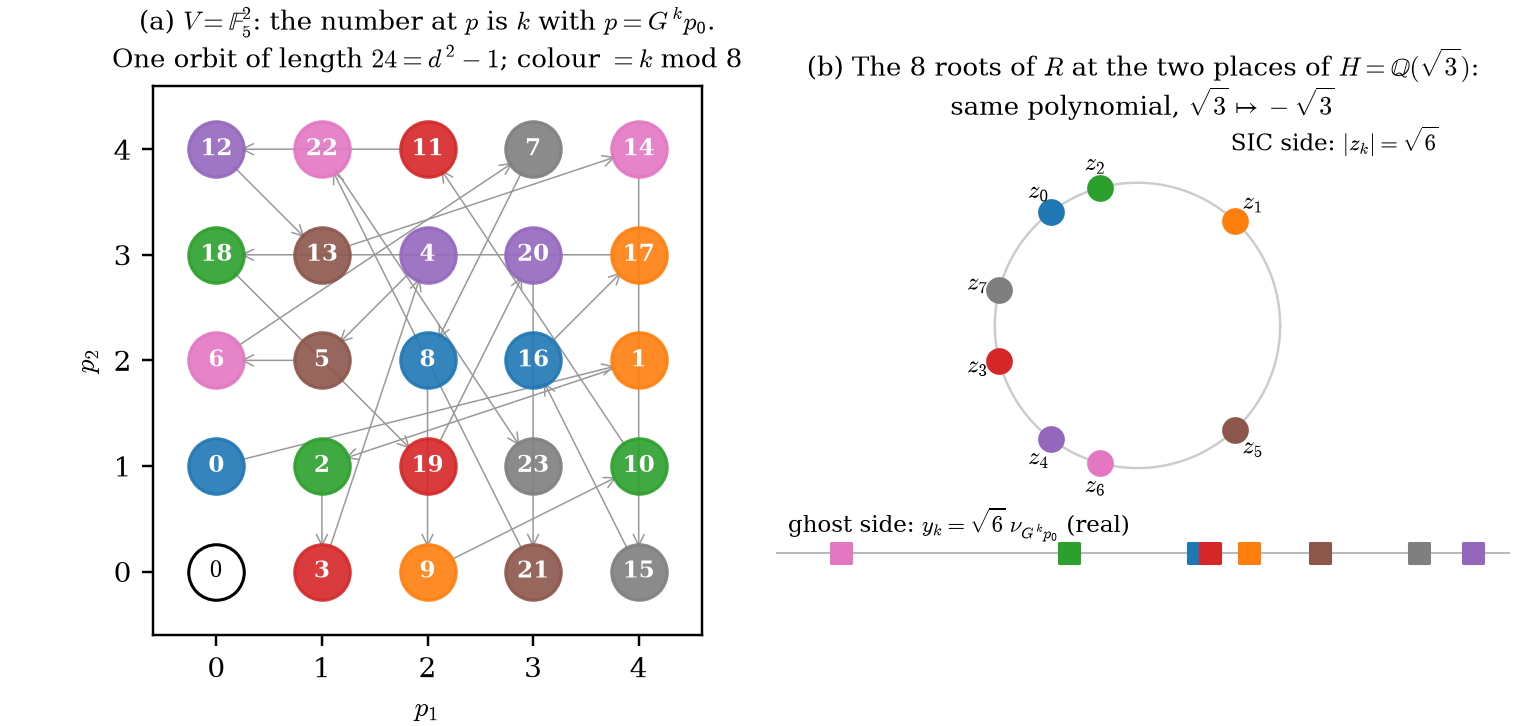}
\caption{The $d=5$ orbit. (a) Starting at $(0,1)$, the matrix $G$ in
Section~\ref{s:example} visits all $24$ nonzero labels. Numbers give
positions $k$ in the orbit and colours give the eight possible $k\bmod N$.
Negation moves a label $12=3N/2$ positions. (b) The roots of the
same polynomial $R\in\Q(\sqrt3)[X]$ at the two real embeddings:
real on the ghost side and on $|z|=\sqrt6$ on the SIC side.}
\label{fig:orbit}
\end{figure}

A ghost keeps the rank-one idempotent and reciprocal-product equations
but drops Hermiticity. Thus its projector is not an orthogonal
projector and does not give a measurement. The ghost overlaps used
here are real and need not have constant modulus. In dimension $5$,
one can see the point of this relaxation in Figure~\ref{fig:orbit}b:
the same polynomial $R$ has eight real roots at one embedding of
$\Q(\sqrt3)$ and eight roots on $|z|=\sqrt6$ at the other. The change
of embedding suggests which algebraic numbers to test for a SIC.

AFK supply a formula on the ghost side. It evaluates a
Shintani--Faddeev cocycle at a real quadratic point, using products
of double-sine values. Matching these numerical values to algebraic
ones is the search; it does not identify our certified SICs as
Galois conjugates of the analytic ghosts.

\subsection{\texorpdfstring{The field $H$}{The field H}}
Put $\Delta=(d+1)(d-3)$ and $K=\Q(\sqrt\Delta)$. We use the
wide Hilbert class field $H$ of $K$, the largest abelian extension
unramified at finite and infinite places. If $h$ is the class number
of $K$, then $[H:K]=h$ and $[H:\Q]=2h$, which is $4$ or $8$ in the
four dimensions of Theorem~\ref{t:main}. The motivation is that a
cycle of $N$ overlap values is expected to be permuted by an action
fixing $H$. Its product polynomial $R$ should then have coefficients
in $H$, where each coefficient takes only $2h$ basis coordinates.
We use this expectation to look for $R$. The exact proof needs the
polynomial $h_d$ defining the coefficient field, not its separate
identification as a class field.

There are $h$ real embeddings extending each of the two embeddings
of $K$. We call the places at which the chosen $\sqrt\Delta$ is
positive the ghost places. They correspond to the ghost multiplet,
one member per ideal class. A real place with the opposite sign is
called a SIC place here. The name describes the candidate search,
not a conclusion that the places exchange exact analytic solutions.

\begin{table}[ht]
\centering\small
\begin{tabular}{@{}lp{0.66\textwidth}@{}}
\toprule
Symbol & Meaning (first use)\\
\midrule
$d$, $V=\F_d^2$ & dimension (an odd prime $\equiv2\bmod 3$); label space of the displacements\\
$J=d+1$ & scale: $z_0=J$, and $|z_q|^2=J$ for a SIC\\
$\tau=-e^{\pi i/d}$, $\omega=\tau^2$ & phases in $D_{a,b}=\tau^{ab}X^aZ^b$; $\tau$ is a primitive $d$th root of unity since $d$ is odd\\
$[v,q]=v_2a-v_1b$ & symplectic form on $V$, for $q=(a,b)$\\
$z_q$ & coefficient of $D_q$ in $dJ\,\Pi$, eq.~\eqref{eq:projector}\\
$N=(d^2-1)/3$ & length of the coefficient cycle used in the certificates\\
$\Delta=(d+1)(d-3)$, $K$, $H$ & discriminant, real quadratic field, wide Hilbert class field; $[H:\Q]=2h$\\
$h_d(x)$, $a$ & monic polynomial defining $H$, and its root (the generator)\\
$\nu_p$ & real normalised ghost overlaps, with $\nu_p\nu_{-p}=1$; $y=\sqrt J\,\nu$ uses the coefficient scale of $z$\\
$R$, $T$ & recognised polynomials of degree $N$ and $\le N-1$; $T(y_k)/R'(y_k)=y_{k+1}$ (search only)\\
$G$, $\lambda$, $M$, $q_0$ & labelling matrix, twist, $M=\operatorname{diag}(1,\lambda)G\operatorname{diag}(1,\lambda)^{-1}$, $q_0=(0,\lambda)$\\
$P_i$, $\delta_i$, $s_i=S_i/\delta_i$ & certificate polynomials over $H$, their discriminants, and the shift maps\\
$A$, $\mathcal D$ & certificate numerator; $\mathcal D=\operatorname{disc}(h)\prod_i\delta_i$, so $z_{q_0}=A/\mathcal D$\\
$\ell$, $m$, $U$ & split prime, lifting exponent, archimedean bound (Table~\ref{tab:check})\\
\bottomrule
\end{tabular}
\caption{Symbols used in the search and in the exact certificate.}\label{tab:notation}
\end{table}

\section{Projector and coefficient equations}\label{s:equations}
In the displacement basis, multiplication gives a finite sum for
each coefficient of $\Pi^2$. This makes it possible to check
idempotence without constructing a numerical matrix.

Write $V=\mathbb F_d^2$, $J=d+1$, $\tau=-e^{\pi i/d}$ and $\omega=\tau^2$. In the standard basis set $X e_k=e_{k+1}$, $Z e_k=\omega^k e_k$ (indices are modulo $d$), and $D_{a,b}=\tau^{ab}X^aZ^b$. For $q=(a,b)$ and $v=(v_1,v_2)$ put $[v,q]=v_2a-v_1b$. Then $D_vD_{q-v}=\tau^{[v,q]}D_q$ and $D_q^*=D_{-q}$.

For coefficients $z_q$ with $z_0=J$, define
\begin{equation}\label{eq:projector}
 \Pi=\frac{1}{dJ}\sum_{q\in V} z_qD_q.
\end{equation}
If $z_{-q}=\overline{z_q}$, $z_qz_{-q}=J$ for $q\ne0$, and
\begin{equation}\label{eq:conv}
 \sum_{v\in V} z_vz_{q-v}\tau^{[v,q]}=dJz_q
 \qquad (q\in V),
\end{equation}
then $\Pi$ is Hermitian, idempotent, and has trace $1$. Thus it is a rank-one orthogonal projector. Orthogonality of the displacement basis gives $\tr(\Pi D_q)=z_{-q}/J$. Therefore its WH orbit has the SIC overlaps. The Gram matrix of the $d^2$ projectors is invertible, since it is the sum of $d/(d+1)$ times the identity and $1/(d+1)$ times the all-ones matrix. The displacements average every trace-one matrix to $I/d$, which gives the POVM normalization. For example, the zeroth column before normalization has coordinates
\[
 v_a=\frac{1}{dJ}\sum_{b\in\mathbb F_d}z_{(a,b)}\tau^{ab}.
\]
If it is nonzero it spans the fiducial line; otherwise any nonzero column gives the same line. The $q=0$ equation in \eqref{eq:conv} is automatic from the product equation, since $J^2+(d^2-1)J=dJ^2$.

\paragraph{What the three checks mean.} Comparing the coefficients of
$D_q$ in $\Pi^2$ and $\Pi$ gives the convolution equation. Taking
adjoints replaces $q$ by $-q$ and conjugates the coefficient, so
Hermiticity requires $z_{-q}=\overline{z_q}$. Once that holds, the
product identity $z_qz_{-q}=J$ gives
$|\tr(\Pi D_q)|^2=1/J$ at each nonzero displacement. The modular
proof checks the product and convolution identities; a separate
root-isolation step checks conjugation at the chosen complex place.

\paragraph{Why one label suffices.} In the convolution at $q=M^kq_0$, substitute $v=M^ku$. This shifts the coefficient sequence by $k$ and raises the phase generator to the power $(\det G)^k$. The verifier therefore checks the equation at $q_0$ for each compatible shifted tuple, not just one tuple. The $q=0$ equation follows separately from the product identities.

\section{\texorpdfstring{A complete worked example: $d=5$}{A complete worked example: d=5}}\label{s:example}
A SIC is already known for $d=5$ \cite{Zauner}. This is the smallest
prime $d\equiv2\pmod3$ after $2$, and the example is small enough to
print the certificate. Here $J=6$, $N=8$, and $\Delta=12$. The field
$K=\Q(\sqrt{12})=\Q(\sqrt3)$ has class number $1$, so $H=K$ and
$[H:\Q]=2$. In Steps~1--5 we locate the candidate. Steps~6--7 can be
checked on their own. We use $\sqrt3$ for the element positive at the
ghost place.

\subsection{Step 1: the ghost from the AFK formula}
In this dimension there is one ideal class. It is represented by
$x^2-3y^2$, which has discriminant $12$ and real quadratic point
$\rho=\sqrt3$. Its automorph is the matrix of the unit $2+\sqrt3$,
$L=\left(\begin{smallmatrix}2&3\\1&2\end{smallmatrix}\right)$.
The first power of $L$ equal to the identity modulo $5$ is
$A=L^3=\left(\begin{smallmatrix}26&45\\15&26\end{smallmatrix}\right)$.
These are the inputs to the AFK cocycle evaluation. For each needed
label, decompose $A$ into the generators
$T=\left(\begin{smallmatrix}1&1\\0&1\end{smallmatrix}\right)$ and
$S=\left(\begin{smallmatrix}0&-1\\1&0\end{smallmatrix}\right)$.
Multiply the corresponding double-sine values and the phase in
\cite[Def.~2.11]{AFK}. The program evaluates the seed overlaps in the
first two rows at about $22$ working digits. After refinement, there
are $24$ nonzero labels, with eight values repeated three times each.
Here are numerical representatives of those eight values:
\[
\begin{array}{c|cccc}
p & (0,1)&(1,0)&(2,0)&(1,2)\\ \hline
\nu_p & 0.424836 & 0.506964 & 0.782391 & 1.278134
\end{array}
\]
\[
\begin{array}{c|cccc}
p & (3,1)&(0,2)&(0,4)&(0,3)\\ \hline
\nu_p & 1.972527 & -2.076946 & 2.353850 & -0.481476
\end{array}
\]
The log also gives all $24$ values to $20$ digits. The reciprocal
pairs $(0,1),(0,4)$ and $(0,2),(0,3)$ illustrate the ghost condition
$\nu_q\nu_{-q}=1$, which becomes $z_qz_{-q}=J$ at the scale of the
certificate.

\subsection{Step 2: Newton refinement}
\emph{Input:} the $\sim$22-digit seed. \emph{Output:} the same ghost to working precision.
The seed reconstruction gives a vector $\psi$ and a parity sign
$\lambda_{\rm gh}$. The refinement described in
Section~\ref{ss:s2} varies $\psi$, not two independent vectors. In this
run the working precision was raised through $15,30,60,120,240,300$
digits. The archived worked-example log evaluates its residual at
$100$ working digits and reports
$\max_p|\nu_p\nu_{-p}-1|\approx7.14\times10^{-102}$. This numerical
check is separate from the exact proof.

\subsection{\texorpdfstring{Step 3: the polynomials $R$ and $T$, recognised over $H$}{Step 3: the polynomials R and T, recognised over H}}
\emph{Input:} the refined ghost. \emph{Output:} two polynomials with integer coordinates in $\Z[\sqrt3]$.
The labelling matrix is $G=\left(\begin{smallmatrix}2&4\\3&2\end{smallmatrix}\right)$ ($\det G\equiv2$), with $\lambda=1$, so $M=G$ and $q_0=(0,1)$. Its orbit (Figure~\ref{fig:orbit}a) begins
$(0,1),(4,2),(1,1),(1,0),(2,3),(1,2),(0,2),(3,4),\ldots$
and has length $24$; the ghost values along it repeat with period $N=8$, and $G^{12}q=-q$ for every $q$. Put $y_k=\sqrt6\,\nu_{G^kq_0}$ for $k=0,\dots,7$:
\[
y_k\approx 1.0406,\ 1.9165,\ -1.1794,\ 1.2418,\ 5.7657,\ 3.1308,\ -5.0875,\ 4.8317 .
\]
Start with the approximate sequence $y_k$. The product over its
roots gives $R(X)=\prod_{k<8}(X-y_k)$. For a transition from one
root to the next use
\[
 T(X)=\sum_k y_{k+1}\prod_{j\ne k}(X-y_j),
 \qquad T(y_k)/R'(y_k)=y_{k+1}.
\]
The index $k+1$ is taken modulo $8$. To recognise the coefficients
of $R$, first divide $[X^{8-k}]R$ by $6^{\lfloor k/2\rfloor}$.
We look for the scaled coefficient $c_k$ in the form $m+n\sqrt3$
with integers $m,n$. The three-dimensional LLL lattice favours
agreement at the ghost place and a conjugate of size at most
$\sqrt6\binom 8k$ at the SIC place. This bound comes from elementary
symmetric functions of roots of modulus $\sqrt6$; the third
coordinate accounts for the constant in the relation. For instance,
$c_1=-11.66025403784438646763723\ldots$ gives $-3-5\sqrt3$. Its
conjugate is about $5.66$, below $8\sqrt6\approx19.6$. The resulting
polynomial is
\[
\begin{aligned}
R(X)={}&X^8+(-3-5\sqrt3)X^7+3\cdot6\,X^6+(24+10\sqrt3)\,6X^5\\
&+(-15-10\sqrt3)\,36X^4+(24+10\sqrt3)\,36X^3\\
&+3\cdot216\,X^2+(-3-5\sqrt3)\,216X+1296,
\end{aligned}
\]
and $T(X)=\sum_k 6^{\lfloor (k+1)/2\rfloor}t_kX^{7-k}$ with $(t_k)=(3+5\sqrt3,\,-16-5\sqrt3,\,33+35\sqrt3,\,-5+5\sqrt3,\,-90-30\sqrt3,\,12+15\sqrt3,\,-9+5\sqrt3,\,-3)$. The coefficients of $\prod(X-y_k)$ agree with these exact values to $10^{-97}$ at the ghost place. This agreement is \emph{evidence}, not proof: nothing at this stage shows that $R$ is the exact polynomial behind the ghost.

\subsection{Step 4: the SIC side}
\emph{Input:} $R$, $T$. \emph{Output:} a numerical SIC.
At the other embedding take $\sqrt3=-1.732\ldots$. The eight roots
lie on $|z|=\sqrt6$ (Figure~\ref{fig:orbit}b); Step~7 gives the exact
root bounds. To see the candidate numerically, start at the root
shown in the first row and follow the map $T/R'$. The orbit closes
after eight steps:
\[
\begin{array}{c|c|c}
k & z_k & \text{label } G^kq_0\\ \hline
0 & -1.477063+1.954044i & (0,1)\\
1 & \phantom{-}1.666790+1.794940i & (4,2)\\
2 & -0.646806+2.362550i & (1,1)\\
3 & -2.373048-0.607159i & (1,0)\\
4..7 & \overline{z_0},\ \overline{z_1},\ \overline{z_2},\ \overline{z_3} & (2,3),(1,2),(0,2),(3,4)
\end{array}
\]
Put $z_{k\bmod8}$ at label $G^kq_0$ and put $J=6$ at label $(0,0)$.
The resulting matrix in \eqref{eq:projector} has trace $1$ by
construction. The numerical idempotence and Hermiticity residuals in
the matrix $1$-norm are each below $10^{-100}$. Its normalised zeroth
column is
\[
\begin{aligned}\psi\approx\bigl(&0.241679,\ 0.342187-0.236746i,\ 0.040410+0.195810i,\\ &0.674065-0.195810i,\ -0.423938+0.236746i\bigr),\end{aligned}
\]
and all $24$ overlaps $|\langle\psi,D_p\psi\rangle|^2$ equal $1/6$ to working precision (Figure~\ref{fig:sic}b). The exact check below does not take this decimal vector as input.

\subsection{Step 5: small-degree coordinates (periods)}
Because $R$ has degree $8$, we can use it directly in the certificate.
To see what the period construction does, split its cycle into the
even and odd positions and sum each group. The resulting two values
are approximately $-4.2477$ and $-1.4125$ at the SIC place. In
$H[X]/(R)$, reducing the sums of the iterates of the shift from Step~6
gives their sum $3+5\sqrt3$ and their product $6$. They satisfy
\[
 v^2-(3+5\sqrt3)v+6=0.
\]
The discriminant is $15(1+\sqrt3)^2$. Thus these periods generate
$H(\sqrt5)=H(\tau+\tau^{-1})$. In the larger dimensions sums over more
residue classes supply candidate coordinates of similarly small
degrees. There the sums and the interpolation are computed modulo a
prime power (Section~\ref{ss:s5}).

\subsection{Step 6: the exact certificate}
Take $h(a)=a^2-3$ and use $a=-\sqrt3$ in the coefficient field. Thus
$a$ is positive at the SIC place. The shift is $s(X)=S(X)/216$ and the
real cyclotomic coordinate is $\theta(X)=\Theta(X)/648$. Here are the
two numerator polynomials, with rows indexed by the power of $X$:
\begin{center}\small
\begin{tabular}{rll}
\toprule
Power & coefficient of $S$ & coefficient of $\Theta$\\
\midrule
7 & $8-4a$ & $9-4a$\\
6 & $-75+47a$ & $-81+51a$\\
5 & $48-18a$ & $63-27a$\\
4 & $1926-1098a$ & $2052-1170a$\\
3 & $-6336+3708a$ & $-7128+4140a$\\
2 & $3240-1728a$ & $4428-2376a$\\
1 & $9288-4968a$ & $10368-5616a$\\
0 & $-7128+4536a$ & $-9720+5832a$\\
\bottomrule
\end{tabular}
\end{center}
Using $a^2=3$ and reducing modulo $R$ gives
\[
 sR'=T,\quad R(s)=0,\quad s^{\circ8}(X)=X,\quad
 \theta^2+\theta-1=0,\quad \theta(s(X))=\theta(X)^2-2.
\]
Here $s^{\circ j}$ means $j$ iterations of the map. The last two
identities mean that $\theta=\tau+\tau^{-1}$ for a primitive fifth
root $\tau$, and the shift carries it to $\tau^2+\tau^{-2}$.
This matches $\det G=2$. Either of the two inverse phase choices
with a given $\theta$ gives the same convolution: interchange
$v$ and $q-v$ in the sum.

\subsection{Step 7: the split-prime proof}
\emph{Archimedean bound.} At the ghost place, evaluating $R$ at the endpoints gives a sign change in each of these rational intervals:
\[
\begin{gathered}
(-5.088,-5.087),\quad(-1.180,-1.179),\quad(1.040,1.041),\quad(1.241,1.242),\\
(1.916,1.917),\quad(3.130,3.131),\quad(4.831,4.832),\quad(5.765,5.766).
\end{gathered}
\]
At the SIC place, put $u=z+6/z$. Then $R(z)/z^4$ is
\[
 u^4+(-3-5\sqrt3)u^3-6u^2+(198+150\sqrt3)u-684-360\sqrt3,
\]
with $\sqrt3$ read as negative. Its four real roots are bracketed by
$(-4.75,-4.70)$, $(-3,-2.9)$, $(-1.3,-1.25)$, and $(3.3,3.4)$.
For the sign evaluations use the rational bounds
\[
1.73205080756887729352744<|\sqrt3|<1.73205080756887729352745.
\]
These four intervals lie inside $(-2\sqrt6,2\sqrt6)$, so $z^2-uz+6=0$
has two conjugate roots of modulus $\sqrt6$ for each $u$. These are all
eight roots at the SIC place. Thus at either place $|z|\le5.766$, and
$U=7$ bounds both $|z_q|$ and $J$. The two identity numerators are then
bounded by $(2d^2+1)U^2=2499$.

\emph{Split prime.} Use $\ell=181$ and $m=2$, so the modulus is
$Q=32761>2499$. The roots of $a^2-3$ modulo $181$ are $33$ and $148$.
At these roots, respectively, the shift cycles the eight simple roots
of $R$ in the orders
\[
\begin{array}{c|rrrrrrrr}
 a\bmod181 &\multicolumn{8}{c}{\text{roots in shift order}}\\
 33  &47&119&125&69&81&105&71&126\\
 148 &18&140&152&101&121&44&31&104
\end{array}
\]
To lift a simple root $r$ of $f$, take
$r-f(r)f'(r)^{-1}\pmod Q$. Lift $a$ first, then specialise $R$ at its
lift before lifting the eight roots. Use $w=27916$, the lift of the
primitive fifth root $42\pmod{181}$. For each starting root $z$, set
$z_j=s^{\circ j}(z)$, and take $\tau=w^e$ for an $e\in\{1,2,3,4\}$
with $w^e+w^{-e}=\theta(z)\pmod Q$. Evaluate \eqref{eq:conv} at $q_0=(0,1)$:
put $z_v=z_{j\bmod8}$ for $v=G^j q_0$ and put $z_{(0,0)}=6$.
In these coordinates the sum is
\[
 \sum_{i,j=0}^4 z_{(i,j)}z_{(-i,1-j)}\tau^{-i}\pmod Q.
\]
For the first starting root in each fibre the values are:
\begin{center}\small
\begin{tabular}{rrrrrr}
\toprule
$a$ & $z$ & $s^{\circ4}(z)$ & $\theta(z)$ & $\text{sum}$ & $30z\bmod Q$\\
\midrule
26821 &16518&21801&20620&4125&4125\\
5940  &13593&1569 &20620&14658&14658\\
\bottomrule
\end{tabular}
\end{center}
Both rows use $e=1$ (or $4$). Repeating this calculation at all $16$
starting roots gives the convolution congruence and
$z\,s^{\circ4}(z)=6\pmod Q$ in every case.

\emph{Conclusion.} Every $181$-adic image of a root tuple reduces to a
listed tuple, with either compatible phase. The algebraic-integer
numerators therefore vanish modulo $181^2$ at every embedding.
Their complex absolute values are at most $2499$, so
Lemma~\ref{l:norm} proves the exact identities. At the SIC place
$|z|=\sqrt6$, and the product identity gives
$s^{\circ4}(z)=6/z=\overline z$. This is the shift to the negative
label, so the projector is Hermitian.

The displayed fiducial uses the upper-half-plane root for which
\[
 -2.954126<z+6/z<-2.954124.
\]
The quartic above changes sign across this interval. The resulting rectangle for $z$ has real part
in $(-1.477063,-1.477062)$ and imaginary part in
$(1.95404,1.95405)$. Evaluating $\Theta/648$ on that rectangle gives
$-1.619<\theta(z)<-1.617$, so the phase $\tau=-e^{\pi i/5}$ of
Section~\ref{s:equations} is compatible, up to inversion. Thus the
printed certificate specifies the exact line whose decimal vector was
shown in Step~4.

Section~\ref{s:exact} applies the same norm argument to the larger
certificates. There the shape of the coordinates and the complex
root-selection check need separate attention.

\section{Locating and specifying the candidate}\label{s:data}
We first explain the search for the four candidates. It starts with
selected ghost overlaps, produces tentative $R,T$ polynomials, and
replaces them with smaller algebraic coordinates. The proof in
Section~\ref{s:exact} starts from the resulting certificate and
does not repeat this search.

The candidate search evaluated AFK's cocycle on the normalized ghost side, refined the complexified projector equations by Newton iteration, and used integer relations over the wide Hilbert class field $H$. The base field was $K=\Q(\sqrt{(d+1)(d-3)})$. At the real place of $H$ with negative image of the chosen positive square root, a recognized monic polynomial $R$ gives approximate scaled overlaps. An auxiliary polynomial $T$ locates the successor by $T/R'$. The seed and the labelling matrix specify a numerical order; none of these recognition steps proves the identities. In particular, $T$ is a transition numerator, not a minimal polynomial.

\subsection{Stage 1: compute the ghost seed}\label{ss:s1}
\emph{Input:} $d$, and one binary quadratic form $Q=\langle a,b,c\rangle$ of discriminant $\Delta_0$ (the discriminant of $K$) for each of the $h$ wide ideal classes. \emph{Output:} for each form, the $2d-1$ ghost overlaps $\nu_p$ with $p$ in the first two rows of $V$, to about $22$ digits.
The \emph{normalized ghost} of \cite{AFK} is the non-Hermitian rank-one idempotent
\[
\Pi_{\mathrm{ghost}}=\frac1d\Bigl(I+\frac{1}{\sqrt{d+1}}\sum_{p\ne0}\nu_pD_p\Bigr),
\]
with $\nu_p$ real and $\nu_p\nu_{-p}=1$; ``normalized'' refers to this scaling by $\sqrt{d+1}$, which makes the $\nu_p$ units rather than numbers of size $1/\sqrt{d+1}$. AFK give $\nu_p$ as an explicit phase $\phi(p)$ times $\mathrm{shin}^{p/d}_A(\rho_Q)$, the Shintani--Faddeev modular cocycle evaluated at the real root $\rho_Q$ of $Q$, where $A$ is the smallest power of the automorph of $Q$ that is $\equiv I\pmod d$. Concretely, $A$ is factored as $T^{r_1}ST^{r_2}S\cdots ST^{r_{n+1}}$, each factor contributes one value of the double sine function (evaluated by a numerical contour integral of Ponsot type), and the values are multiplied. In $d=5$ this is Step~1 of Section~\ref{s:example}. Here is how the two rows give a starting vector. Put
$g_{m,n}=\nu_{m,n}/\sqrt{d+1}$ and $g_{0,0}=1$. The expansion in
$D_{m,n}$ gives the entries
\[
 (\Pi_{\mathrm{ghost}})_{k+m,k}
   =\frac1d\sum_{n=0}^{d-1}g_{m,n}\tau^{mn}\omega^{nk}.
\]
Thus $m=0,1$ supply the diagonal and the adjacent entries. For a
rank-one matrix $\psi\phi^{\mathsf T}$ the ratio of the adjacent
entry to the diagonal is $\psi_{k+1}/\psi_k$, whenever the sample
diagonal is nonzero. The seed uses these ratios starting at
$\psi_0=\sqrt{|(\Pi_{\mathrm{ghost}})_{0,0}|}$, with the sign of that
diagonal as $\lambda_{\rm gh}$. This is only the initial guess.

\subsection{Stage 2: refine the ghost overlaps}\label{ss:s2}
\emph{Input:} the $22$-digit seed. \emph{Output:} the ghost to $P$ digits.
The refinement uses the parity relation
$\phi_k=\lambda_{\rm gh}\overline{\psi_{-k}}$ from the seed. With
$\xi=-e^{\pi i/d}$ and $\omega=\xi^2$, the quantity fitted by the
code is
\[
 g_{m,n}=\lambda_{\rm gh}\xi^{-mn}
      \sum_k\overline{\psi_{-k}}\,\omega^{-nk}\psi_{k+m}.
\]
It solves the residual equations $g_{0,0}=1$ and
$g_{m,n}g_{-m,-n}=1/(d+1)$ for the first four rows of labels (apart
from the zero label). Each Gauss--Newton step uses the real and
imaginary parts of the residuals, fixes one imaginary coordinate
for the overall phase, and solves a least-squares system. The
refined ghost overlaps are $\nu_{m,n}=\sqrt{d+1}\,g_{m,n}$.
The working targets were $3200$ digits for $d=59,71$, $4000$ for
$d=83$, and $6000$ for $d=89$. These are numerical search steps,
not certified root isolations.

\subsection{\texorpdfstring{Stage 3: integer relations over $H$}{Stage 3: integer relations over H}}\label{ss:s3}
The input is the refined ghost sequence at each ghost place.
The output is a pair of candidate polynomials over $H$, of degrees
$N$ and at most $N-1$ respectively.
Start the ghost labels at $(0,1)$ and follow the labelling orbit.
Scale its values by $\sqrt{d+1}$, and form the product and transition
polynomials $R,T$ as in Step~3 of Section~\ref{s:example}. For $R$,
divide $[X^{N-k}]R$ by $(d+1)^{\lfloor k/2\rfloor}$ before looking
for a coefficient in $\mathcal O_H$. Choose a fixed integral basis
of that ring. We seek the $2h$ integer coordinates of each
coefficient, using the $h$ approximations at the ghost places and
bounds at the $h$ sign-switched places. In particular, the bound
for a scaled coefficient of $R$ at a SIC place is
$\sqrt{d+1}\binom Nk$, as follows from the expected root moduli.

PARI's LLL reduction uses a lattice of dimension $2h+1$. The
coordinates measure errors at the $h$ ghost places and sizes at
the $h$ other places, with one additional coordinate for the
constant term. The precision and the scale of the coefficient
determine the relative weights in the lattice. The output consists
of plausible integer coordinates, not a uniqueness proof. The
recognised integers reach about $900$--$3100$ digits in these runs,
which explains the working precisions in Stage~2.

\subsection{Stage 4: the SIC side}\label{ss:s4}
Evaluate $R,T$ at the sign-switched place. Newton iteration finds
one root of $R$; $T/R'$ predicts the next, which Newton then refines.
To turn the resulting cycle into a candidate projector, assign its
$N$ values to the $d^2-1$ labels using $M$. Choose $\lambda$ by the
numerical idempotence and Hermiticity tests. We retain the start of
the cycle as a seed and the matrix data as the ordering convention.

\subsection{Stage 5: small-degree coordinates}\label{ss:s5}
For exact verification we replace the degree-$N$ polynomial
($1160\le N\le2640$) by several smaller factors. At a prime $p$
where the needed polynomials split, lift the roots of $R$ modulo a
power of $p$ and order them using $T/R'$. Sum the roots over classes
of the cycle index modulo a chosen factor degree $s$. These $s$
period values give a trial degree-$s$ polynomial; powers of the
roots can be used in the sums to distinguish otherwise coincident
periods. Interpolation in the period coordinates recovers a trial
formula for the initial overlap. The first three dimensions have
a separate real cyclotomic coordinate. For $d=89$ two compatible
period maps encode it instead; see Section~\ref{ss:cert}.

The exact coordinates were found by lifting the split roots of $R$ at a single prime. The tentative transition $T/R'$ orders these roots modulo the prime power, and sums over congruence classes of indices give small-degree period candidates. Interpolation in the period variables (and, where possible, the real cyclotomic coordinate) gives candidate coordinates of the overlap. The period discriminants are used to clear the interpolation denominators. This reconstruction is a search procedure; the independent verification uses the resulting coefficient arrays but does not use the reconstructed $R$ identities or assume the interpolation produced the correct answer.

\subsection{The certificate}\label{ss:cert}
The verifier takes the factors and the coefficient numerator
from the certificate rather than recomputing them from $R,T$.
For $d=59,71,83$, the first factor in each product
$1160=29\cdot8\cdot5$, $1680=35\cdot16\cdot3$, and
$2296=41\cdot8\cdot7$ is the degree of the real cyclotomic
coordinate. For $d=89$ the factor degrees are
$2640=16\cdot3\cdot5\cdot11$. Here $44$ and $2640/44=60$ are not
coprime, so the certificate uses the degree-$4$ and degree-$11$
Gaussian periods in place of an independent degree-$44$ variable.

The exact certificate uses a different representation. It specifies a monic $h$, the minimal polynomial of a generator $a$ of $H$, and monic polynomials $P_i$ over $H$ with integral coefficients and nonzero discriminants $\delta_i$. It also specifies maps $s_i=S_i/\delta_i$ with $P_i(s_i(x))=0$ in $H[x]/(P_i)$. Formulae for the integer numerator $A$ are encoded in the certificate. With $\mathcal D=\operatorname{disc}(h)\prod_i\delta_i$, the starting coefficient is $A/\mathcal D$ evaluated at a tuple of roots. The coordinates of $A$ are ordinary integers in the power basis of the displayed generators. The finite-quotient proof below uses this representation directly; the degrees listed are degrees of the defining polynomials, not an assertion about the minimal field of a fiducial.

\paragraph{How to read the arrays.}
In \texttt{cos59.json}, \texttt{cos71.json}, and \texttt{cos83.json},
\texttt{H} gives the coefficients of $h$ in increasing powers,
\texttt{Hdisc} is its polynomial discriminant, and \texttt{F}
is the polynomial of the real cyclotomic coordinate. An inner row
in \texttt{P}, \texttt{PD}, or \texttt{PS} is an integer numerator
in increasing powers of $a$; divide it by \texttt{Hdisc} before
using it as a coefficient in $H$. These three arrays give $P_i$,
$\delta_i$, and the polynomial $S_i$, respectively, so the shift
requires the further division $s_i=S_i/\delta_i$.

The array \texttt{z} is the numerator $A$ in lexicographic power
order: the exponent of $a$ comes first, followed by the exponent
of the real cyclotomic coordinate, then the exponents of the
$P_i$ roots in list order. The last exponent varies fastest.
Each exponent ranges from zero to one less than the corresponding
polynomial degree. For $d=89$, \texttt{tower89-full.json} has the
same layout except that the real cyclotomic coordinate is omitted.
The two maps in \texttt{period89.json} use the first and fourth
roots to select the compatible phase. Across the four dimensions,
\texttt{z} alone contains $35\,744$ integers, which is why these
arrays are supplied separately rather than printed.

Let $G$ and $\lambda$ be as in Table~\ref{tab:label}. Put $M=\operatorname{diag}(1,\lambda)G\operatorname{diag}(1,\lambda)^{-1}$ and $q_0=(0,\lambda)$. In each case $M$ has a single orbit of length $d^2-1=3N$ on $V\setminus\{0\}$. We label $z_{M^k q_0}$ by evaluating the expression $A/\mathcal D$ at the $k$th transform of the starting tuple and use its period $N$. The shift acts by $s_i$ on the $P_i$ roots and by $\tau\mapsto\tau^{g}$ on the cyclotomic coordinate, with $g=\det G$. The $H$ root is unchanged. Direct enumeration gives $-q_0=M^{3N/2}q_0$.

\begin{table}[t]
\centering\small
\begin{tabular}{rrrrrr}
\toprule
$d$ & squarefree radicand of $K$ & $[H:\Q]$ & $N$ & $G$ (row order) & $\lambda$\\
\midrule
59 & 210 & 8 & 1160 & $(27,49;14,27)$ & 11 \\
71 & 34 & 4 & 1680 & $(70,35;24,70)$ & 20 \\
83 & 105 & 4 & 2296 & $(15,2;32,66)$ & 17 \\
89 & 215 & 4 & 2640 & $(44,66;9,44)$ & 29 \\
\bottomrule
\end{tabular}
\caption{Coefficient fields and WH labels.}\label{tab:label}
\end{table}
The certificate contains the following defining polynomials for the $H$ generator (in the order given in Table~\ref{tab:label}):
\begin{align*}
 h_{59}(x)&=x^8-2x^7-39x^6+34x^5+398x^4-82x^3-1091x^2-606x-89,\\
 h_{71}(x)&=x^4-2x^3-11x^2+12x+2,\\
 h_{83}(x)&=x^4-13x^2+16,\\ h_{89}(x)&=x^4-2x^3-87x^2+88x+1721.
\end{align*}
PARI/GP computed the wide Hilbert class fields and independently checked the isomorphism with the fields defined by these polynomials.
The proof only requires the displayed fields and algebraic root conditions, not this class-field identification.
The script \texttt{classfield\_check.py} reproduces the PARI calculation. It certifies the class group of $K$ with \texttt{bnfcertify}, computes the wide Hilbert class field with \texttt{bnrclassfield}, and uses \texttt{nfisisom} to compare with $\Q[x]/(h_d)$. The four checks pass; the field discriminants in dimension order are $497871360000$, $18496$, $11025$ and $739600$.

The selected $H$ root is the least real root of $h$. The remaining roots are selected by the specified cyclotomic value and the tuple uniquely nearest to the recorded seed as measured by $z_{q_0}$, with the resulting distance less than $10^{-48}$. The root separation checks are part of the verifier. For dimensions $59,71,83$, the cyclotomic coordinate in $A$ is $\tau+\tau^{-1}$, of degree $(d-1)/2$, and the $P_i$ degrees are respectively $(8,5)$, $(16,3)$, and $(8,7)$. For $d=89$, the $P_i$ degrees are $(16,3,5,11)$. There is no separate cyclotomic variable in $A$ for this case. Instead, explicit maps on the first and fourth factors send their roots to Gaussian periods of degrees $4$ and $11$ at the same primitive root. The two period values identify that primitive root up to inversion. The verifier checks that the two period values transform by the claimed cyclotomic shift, both in the split fibres and by matching isolated roots along the selected complex cycle.

\paragraph{What the seed selects.} The field \texttt{sic\_choice.z0\_approx} in \texttt{sic\_certificate\_d}$d$\texttt{.json} is a $60$-digit locator for $z_{q_0}$. Root isolation checks that precisely one tuple at the chosen embedding matches it within the stated tolerance. The verifier takes the coefficients from that algebraic tuple, not from the digits in the seed.

\section{Exact verification}\label{s:exact}
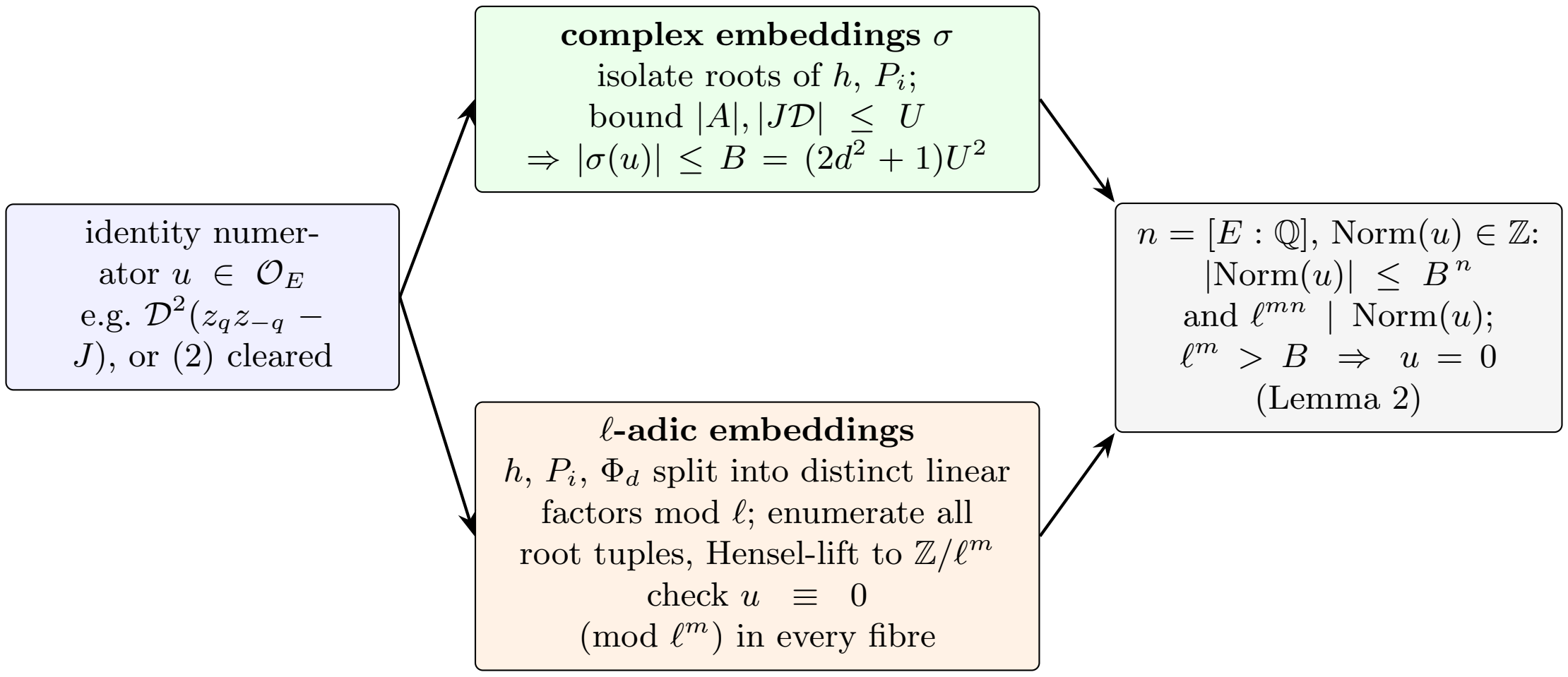
\begin{figure}[t]
\centering
\begin{tikzpicture}[font=\footnotesize, >=Stealth,
  b/.style={draw, rounded corners=2pt, align=center, inner sep=4pt},
  arr/.style={->, thick}]
\node[b, fill=blue!6, text width=3.4cm] (u) {identity numerator $u\in\mathcal O_E$\\ e.g.\ $\mathcal D^2(z_qz_{-q}-J)$, or \eqref{eq:conv} cleared};
\node[b, fill=green!8, text width=5.0cm, above right=0.1cm and 0.7cm of u] (c) {\textbf{complex embeddings $\sigma$}\\ isolate roots of $h$, $P_i$; bound $|A|,|J\mathcal D|\le U$\\ $\Rightarrow|\sigma(u)|\le B=(2d^2+1)U^2$};
\node[b, fill=orange!10, text width=5.0cm, below right=0.1cm and 0.7cm of u] (p) {\textbf{$\ell$-adic embeddings}\\ $h$, $P_i$, $\Phi_d$ split into distinct linear factors mod $\ell$; enumerate all root tuples, Hensel-lift to $\Z/\ell^m$\\ check $u\equiv0\pmod{\ell^m}$ in every fibre};
\draw[arr] (u.east) -- (c.west); \draw[arr] (u.east) -- (p.west);
\node[b, fill=gray!8, text width=3.9cm, right=0.7cm of $(c.east)!0.5!(p.east)$] (n) {$n=[E:\Q]$, $\mathrm{Norm}(u)\in\Z$:\\ $|\mathrm{Norm}(u)|\le B^{\,n}$ and $\ell^{mn}\mid\mathrm{Norm}(u)$;\\ $\ell^m>B\ \Rightarrow\ u=0$\\ (Lemma~\ref{l:norm})};
\draw[arr] (c.east) -- (n.north west); \draw[arr] (p.east) -- (n.south west);
\end{tikzpicture}
\caption{The norm argument. The complex roots bound the size of
the norm, while the split fibres show its divisibility by a prime
power. Table~\ref{tab:check} gives the prime, lift exponent, and
bit length of the complex bound.}\label{fig:splitprime}
\end{figure}

For each identity, clear the certificate denominators and call
the resulting numerator $u$. The complex calculation bounds
$|\sigma(u)|$ at every embedding. The modular calculation shows
that each $\ell$-adic image is divisible by $\ell^m$. If
$\ell^m$ exceeds the complex bound, the integer norm cannot be
nonzero. Figure~\ref{fig:splitprime} shows the two calculations;
Step~7 of Section~\ref{s:example} gives the small case.

\begin{lemma}\label{l:norm}
Let $E$ be a number field and $u\in\mathcal O_E$. Suppose $|\sigma(u)|\le B$ for every complex embedding. If $u$ reduces to zero modulo $\ell^m$ at every embedding of $E$ into $\overline{\Q}_\ell$, with the valuation normalized by $v_\ell(\ell)=1$, and $\ell^m>B$, then $u=0$.
\end{lemma}
\begin{proof}
If nonzero, the integral norm has absolute value at most $B^{[E:\Q]}$ and is divisible by $\ell^{m[E:\Q]}$, a contradiction.
\end{proof}

\paragraph{Why the lifted tuples suffice.} Every $\ell$-adic embedding sends the generators to roots of their defining polynomials. After choosing an image of $a$, simple complete splitting of the specialised polynomials makes each such root the unique Hensel lift of a root modulo $\ell$. The verifier enumerates every resulting tuple, so it covers every embedding of the field generated by the chosen tuple. It need not show that the entire tensor product of the defining algebras is a field.

Fix the prime $\ell$ in Table~\ref{tab:check}; in each case $\ell\equiv 1\pmod d$, so $\Z_\ell$ contains the $d$th roots of unity. The verifier exhausts the simple roots modulo $\ell$ of $h$, of each specialized $P_i$, and of the relevant cyclotomic polynomial, and lifts them by Hensel's lemma. In every case the number of distinct roots modulo $\ell$ equals the degree, so each of these polynomials splits completely into distinct linear factors over $\Z_\ell$. All discriminant denominators evaluated in these fibres are units at $\ell$. The lifted tuples therefore include the reduction of every $\ell$-adic embedding of any number field generated by one of the complex tuples. This argument does not require the tensor product of the defining algebras to be a field. At the complex places we isolate the roots of the same small polynomials and use the triangle inequality on $A$ and $J\mathcal D$ to obtain an integer upper bound $U$ on their absolute values, for every root tuple. The numerator after clearing $\mathcal D^2$ of each product or convolution identity is an algebraic integer of absolute value at most $(2d^2+1)U^2$ at every complex place. The comparison with $\ell^m$ is an exact integer comparison. Thus Lemma~\ref{l:norm} applies and the modular calculations certify algebraic equality, not just congruence at a few primes.

\paragraph{Checking the labels.} Shift the root tuple and the
phase together. Evaluating the equation at $q_0$ over the shifted
tuples checks the equations at every nonzero label. In contrast,
Hermiticity is checked at the selected complex place by identifying
its conjugation permutation.

For clarity, to check \eqref{eq:conv} it suffices to check it at $q_0$ for every root tuple with a compatible primitive $d$th root. In the finite quotient the shift permutes the $N$ tuples of each $H$ fibre in a single $N$-cycle, which the verifier checks, and we evaluate the whole cycle. The two choices $\tau$ and $\tau^{-1}$ for a given real cyclotomic coordinate give the same convolution, by interchanging $v$ and $q_0-v$. In the other equations, substitute $v=M^k u$ and $q=M^kq_0$. The labels shift by $k$, and $[M^ku,M^kq_0]=g^k[u,q_0]$, so the result is the checked equation at the shifted tuple and $\tau^{g^k}$. The check for the product identity likewise uses the half-period shift. At the selected complex tuple, root isolation and the exact $s_i$ equations identify the half-period action on each root with its complex conjugate. Because the polynomials and the transition maps have real coefficients in that embedding, the same is true on its entire cycle. The cyclotomic coordinate used in $A$ is real and fixed by the half-period action. These facts prove Hermiticity of \eqref{eq:projector}; the projector equations then give Theorem~\ref{t:main}.

\begin{table}[htb]
\centering\small
\begin{tabular}{rrrrr}
\toprule
$d$ & $\ell$ & $m$ & bits of bound & independent Arb residual bound\\
\midrule
59 & 27475711 & 118 & 2913 & $<2.58\times 10^{-359}$ \\
71 & 7899887 & 250 & 5706 & $<6.90\times 10^{-358}$ \\
83 & 9761299 & 95 & 2192 & $<4.42\times 10^{-359}$ \\
89 & 6928829 & 618 & 14034 & $<4.26\times 10^{-359}$ \\
\bottomrule
\end{tabular}
\caption{Split-prime identities and independent all-displacement checks. The bits column is the bit length of the integer bound $(2d^2+1)U^2$, and $m$ is the least exponent with $\ell^m$ above it. The Arb column bounds the overlap residuals of the fiducial reconstructed from the $R,T$ candidate (Section~\ref{s:numerics}); it is a numerical enclosure, not part of the exactness argument.}\label{tab:check}
\end{table}

\paragraph{Order of the checks.} The exact verifier proceeds as follows.
\begin{enumerate}[label=(\arabic*)]
\item \emph{Symbolic checks over $H$ (PARI/GP).} $h$ is irreducible with the stated discriminant; each $P_i$ is monic with $\mathcal O_H$-integral coefficients and discriminant exactly $\delta_i\ne0$; each shift map satisfies $P_i(s_i(x))=0$ in $H[x]/(P_i)$. For $d=89$, the period maps are checked in the same way.
\item \emph{Complex side (Arb ball arithmetic).} Isolate all roots of $h$ and of every specialised $P_i$; compute the integer bound $U$ and hence $B=(2d^2+1)U^2$; at the selected embedding find the unique root tuple within $10^{-48}$ of the seed, and verify that the half-period shift acts on it as complex conjugation.
\item \emph{Choose $m$} minimal with $\ell^m>B$ (exact integer comparison).
\item \emph{Checks modulo $\ell^m$.} For each root of $h$, lift all
roots of the specialised factors and check that the shift visits all
$N$ tuples in one cycle. At each shifted tuple, let $A_v$ denote the
numerator of the coefficient at label $v$, taking $A_0=J\mathcal D$.
With the compatible phase check
\[
 A_{q_0}A_{-q_0}=J\mathcal D^2,\qquad
 \sum_{v\in V} A_v A_{q_0-v}\tau^{[v,q_0]}
       =dJ\mathcal D A_{q_0}\quad\pmod{\ell^m}.
\]
The argument above transfers these congruences to every label, and
Lemma~\ref{l:norm} turns them into equalities.
\end{enumerate}
The logs record, for example, ``59 exact finite quotient fibre \dots{} all 1160 checks passed'' for each of the $8$ fibres in $d=59$, and similarly for the other dimensions.

\section{Independent numerical verification and scope}\label{s:numerics}
Independently of the exact verifier, we reconstruct the fiducial
from $R,T$ and enclose all its overlaps. We then compare the ordered
values from that reconstruction with the certificate values. A small
reported difference is an agreement check, not an algebraic identity.

An independent Arb calculation isolates the roots of $R$ in pairwise disjoint rectangles using the derivative and an interval contraction. It uses the supplied decimal vectors only as numerical root locators. At the selected negative real embedding it reconstructs a normalized column of the displacement expansion and directly checks every nonzero displacement at 360 working decimal digits. The last column of Table~\ref{tab:check} bounds the residuals for this reconstruction. A separate comparison shows that the ordered, scaled overlap values from the exact coordinates agree with those isolated from $R$ to within $1.4\times 10^{-345}$, using certified numerical enclosures.
This comparison is not an equality claim for $R$ or $T$; the exact proof uses only the small-polynomial coordinates and verified identities. In particular, it does not prove that the constructed SICs are Galois conjugate to the AFK ghost SICs; that identification remains unproved. Thus neither a claim about the minimal polynomial of a Stark unit nor a Liouville argument applied to rounded decimal vectors is needed.

\section{How to verify the certificates}\label{s:verify}
Start in the unpacked verification directory, with the three
subdirectories shown in Appendix~\ref{app:manifest}. Compare the
file hashes with the manifest before running the programs.

\paragraph{The small example.} The following command needs only
Python. It checks the polynomial identities, the rational root
bounds, phase selection and the two modular fibres printed in
Section~\ref{s:example}:
\begin{verbatim}
(cd worked_example_d5 && python3 verify_printed_certificate.py)
\end{verbatim}
The optional \texttt{run\_d5.sh} is the search, not this verifier.

\paragraph{The four exact certificates.} With Python~3.12 on Linux,
install the dependencies and run the exact checkers as follows.
Use the corrected \texttt{exact\_cos.py} identified in the manifest;
the earlier one lacked the modular phase table. Do not use
\texttt{python -O}, since the checks use assertions.
\begin{verbatim}
python3 -m pip install python-flint==0.9.0 cypari==2.5.7 \
    sympy==1.14.0 gmpy2==2.3.2
cd work/independent
python3 exact_cos.py 59
python3 exact_cos.py 71
python3 exact_cos.py 83
python exact89.py
\end{verbatim}
The \texttt{cypari} wheel supplies PARI/GP~2.15.4. The exact checkers
read the arrays here and the label and seed files in
\path{../../input/bundle/}. A successful run prints
\texttt{EXACT SIC VERIFIED} and the dimension. The recorded times,
in dimension order, are $54$\,s, $155$\,s, $76$\,s and $362$\,s.
The last command checks its four fibres in parallel.

\paragraph{Optional cross-checks.} To reproduce the $R,T$ overlap
bounds, run \texttt{arb\_check.py} with five arguments: the certificate
JSON, its decimal fiducial file, the working digits, the exponent in
the initial radius $10^{-r}$, and the output JSON. Input files follow
the pattern \texttt{sic\_certificate\_d}$d$\texttt{.json} and
\texttt{sic\_certificate\_d}$d$\texttt{\_fiducial.txt} under
\texttt{input/bundle/}. The pairs (digits, $r$), in dimension order,
are $(3300,700)$, $(3400,900)$, $(4300,1100)$, and $(6500,1300)$.
Write output to scratch instead of replacing the reference files.
To compare the supplied root boxes with the exact coordinates, run
\texttt{python tower\_match.py D} with \texttt{D} set to 59, 71, or 83, and
\texttt{python tower\_match89.py balls89.json} for $d=89$, from
\texttt{work/independent/}. The four displayed comparison bounds,
in dimension order, are $1.370$, $1.366$, $1.362$ and $1.384$ in units
of $10^{-345}$. Run \texttt{python classfield\_check.py} for the
separate field identification. None of these checks is required for
the exact verification above.

\paragraph{Search code.} The \texttt{stage1.py}--\texttt{stage3.py}
and recovery scripts record the candidate search. They are separate
from the four exact-verification commands. The recorded search took
about $2.5$ hours on one multi-core machine; this is not the cost of
checking the certificate.

\section*{Data availability}
For $d=5$, the verification inputs are printed in the paper. The
integer arrays for the four larger certificates, the verification
programs, and the run logs are available from the author on request.
They have not been deposited publicly. Appendix~\ref{app:manifest}
gives the layout and SHA-256 digests of the files.

The exact verification uses the files in the first two groups of
Appendix~\ref{app:manifest}. The four label-and-seed JSON files supply
a decimal locator as well as $G$ and $\lambda$; the verifier uses the
locator to select the algebraic root tuple, not to evaluate the
identities.

\section*{Use of AI tools}
AI research agents running on Meta's internal agent infrastructure, built on Anthropic's Claude and OpenAI's GPT models, assisted with the literature search, implemented and ran the symbolic and numerical computations, independently checked the certificates using separately written programs, and drafted the manuscript and this expanded exposition. The author directed the work and takes responsibility for the final manuscript.

\appendix
\section{Verification bundle manifest}\label{app:manifest}
The first two groups contain the data and code for the exact
verification. Paths are relative to the bundle root. The later
entries identify the optional searches, cross-checks and logs.
The $d=5$ exact check needs only
\texttt{verify\_printed\_certificate.py}; the search driver needs the
other worked-example files.
{\small
\begin{longtable}{@{}>{\raggedright\arraybackslash}p{0.51\textwidth}>{\raggedright\arraybackslash}p{0.45\textwidth}@{}}
\toprule
\path{input/bundle/export_exact.py} & program\\*[-2pt]
\multicolumn{2}{@{}l@{}}{\scriptsize\texttt{2c6f99fdf4181068787e9ecb787741bd79d8d434e12f4c6debd2161a51f6ad0a}}\\[3pt]
\path{input/bundle/forms.gp} & search pipeline\\*[-2pt]
\multicolumn{2}{@{}l@{}}{\scriptsize\texttt{5d8e084a0990057e56b1c9ccdc7d420dae8e4a6979cb7e8b7153cdb97a4aec9d}}\\[3pt]
\path{input/bundle/ghost.py} & search pipeline\\*[-2pt]
\multicolumn{2}{@{}l@{}}{\scriptsize\texttt{c2c8426f19707276154b51e173f9ad834551614f8f09ddcf96bd94a37076f67e}}\\[3pt]
\path{input/bundle/newton.py} & search pipeline\\*[-2pt]
\multicolumn{2}{@{}l@{}}{\scriptsize\texttt{3854af9c70578decd6f1972f9f038cd14ae170f42eaa96f0610a39f9cbad5acc}}\\[3pt]
\path{input/bundle/NOTE.md} & notes\\*[-2pt]
\multicolumn{2}{@{}l@{}}{\scriptsize\texttt{0f21806e8dbafd2f7553d6dd6df314ff8aa55e78ec1a4eb12bb2a399d1cf710c}}\\[3pt]
\path{input/bundle/seed.py} & search pipeline\\*[-2pt]
\multicolumn{2}{@{}l@{}}{\scriptsize\texttt{4158a2cf0bde43d791e07aceb48e1954f3448ebba4184a843bdee2f70d1fede5}}\\[3pt]
\path{input/bundle/setup.gp} & search pipeline\\*[-2pt]
\multicolumn{2}{@{}l@{}}{\scriptsize\texttt{787ab339117c19bfa3e655cefad81210990ef46b536be36ed3afeba68db07e78}}\\[3pt]
\path{input/bundle/sic_certificate_d23_fiducial.txt} & numerical fiducial, used only to locate roots\\*[-2pt]
\multicolumn{2}{@{}l@{}}{\scriptsize\texttt{eb948994db493a3a8c9d4a07e18125bf1495e8ffc3b5c80e476ab40c4c8e6236}}\\[3pt]
\path{input/bundle/sic_certificate_d23.json} & certificate, labelling data and seed for this dimension\\*[-2pt]
\multicolumn{2}{@{}l@{}}{\scriptsize\texttt{86f871156fd8083a66e1f9e854e9105046320bf9f801c62d83f05e70deb1e293}}\\[3pt]
\path{input/bundle/sic_certificate_d59_fiducial.txt} & decimal fiducial, $d=59$\\*[-2pt]
\multicolumn{2}{@{}l@{}}{\scriptsize\texttt{a0857ab6e5e9d14b806618bda51978b77ba272dcee08b0d6156d4355932cefe1}}\\[3pt]
\path{input/bundle/sic_certificate_d59.json} & certificate, labelling data and seed for this dimension\\*[-2pt]
\multicolumn{2}{@{}l@{}}{\scriptsize\texttt{64369c0217cd8f2c5965c5679b8646ae3e0815e40be0136ea939f6999023b244}}\\[3pt]
\path{input/bundle/sic_certificate_d71_fiducial.txt} & decimal fiducial, $d=71$\\*[-2pt]
\multicolumn{2}{@{}l@{}}{\scriptsize\texttt{72998a47278874afb8a04aa5363222a7f471bb0aae8fa9fdd3fedcef1c5f8b87}}\\[3pt]
\path{input/bundle/sic_certificate_d71.json} & certificate, labelling data and seed for this dimension\\*[-2pt]
\multicolumn{2}{@{}l@{}}{\scriptsize\texttt{035252b4a1654fdafed57a94f425363c886a86ab623776cccafd408f8fa5e552}}\\[3pt]
\path{input/bundle/sic_certificate_d83_fiducial.txt} & decimal fiducial, $d=83$\\*[-2pt]
\multicolumn{2}{@{}l@{}}{\scriptsize\texttt{369eec821c281281de9500442ac6cdb97d513b72f39c7aced6928e840243a097}}\\[3pt]
\path{input/bundle/sic_certificate_d83.json} & certificate, labelling data and seed for this dimension\\*[-2pt]
\multicolumn{2}{@{}l@{}}{\scriptsize\texttt{bfaf5bb1a9818c7a4f897bb362714f2b12a3455151833005e6b97d3d775db996}}\\[3pt]
\path{input/bundle/sic_certificate_d89_fiducial.txt} & decimal fiducial, $d=89$\\*[-2pt]
\multicolumn{2}{@{}l@{}}{\scriptsize\texttt{aef1b82cffa743294442e779bec0c5b6b870850c8e32b953ea69f4b763156d03}}\\[3pt]
\path{input/bundle/sic_certificate_d89.json} & certificate, labelling data and seed for this dimension\\*[-2pt]
\multicolumn{2}{@{}l@{}}{\scriptsize\texttt{2b55ab9511c18fc743eb2bdbecd9c077ce5565188ff58bc3da19ee968699cfee}}\\[3pt]
\path{input/bundle/stage1.py} & search pipeline\\*[-2pt]
\multicolumn{2}{@{}l@{}}{\scriptsize\texttt{9bb68161dad0adaf6f4d396bb5d4bed0b89a1b9f98003483a8a77b13378e5efe}}\\[3pt]
\path{input/bundle/stage2.gp} & search pipeline\\*[-2pt]
\multicolumn{2}{@{}l@{}}{\scriptsize\texttt{ade186dd840da941c1c3f441c4ed8ebd5abea81cfa67a94f5cc9414d04060c90}}\\[3pt]
\path{input/bundle/stage2.py} & search pipeline\\*[-2pt]
\multicolumn{2}{@{}l@{}}{\scriptsize\texttt{7a6617c66e8053af988442eb06d7f07d1208d0e9eb25e9dcc919852633dcb89f}}\\[3pt]
\path{input/bundle/stage3core.gp} & search pipeline\\*[-2pt]
\multicolumn{2}{@{}l@{}}{\scriptsize\texttt{fa3a8d8917c8116a36ea48261b792d2ff05fbd4d9f0c3b6bd249aabfee16ec6d}}\\[3pt]
\path{input/bundle/stage3.py} & search pipeline\\*[-2pt]
\multicolumn{2}{@{}l@{}}{\scriptsize\texttt{134254d8dbcdd761f4d25cd85cdd119a37b586118f6ecda63f7dd86eab555c23}}\\[3pt]
\path{input/bundle/stage4.py} & program\\*[-2pt]
\multicolumn{2}{@{}l@{}}{\scriptsize\texttt{fda08452e65d78cba651673d2aedcd5c4535632706875215e0f416ce2ac1ec71}}\\[3pt]
\path{input/bundle/starkcmp2.py} & program\\*[-2pt]
\multicolumn{2}{@{}l@{}}{\scriptsize\texttt{3fc3be61014349efc762ecd112f9b397d410953919826daf691e130537fb46c4}}\\[3pt]
\path{input/bundle/stark.gp} & search pipeline\\*[-2pt]
\multicolumn{2}{@{}l@{}}{\scriptsize\texttt{9e991f4254c81e4eb94d4e9115864a71a187133065fa45e5109dd5934eb723b5}}\\[3pt]
\path{input/bundle/starksave.py} & program\\*[-2pt]
\multicolumn{2}{@{}l@{}}{\scriptsize\texttt{525f5573623dfae877a81a8f3a05bbfe35ea220ad119a467f612f4b15760e50b}}\\[3pt]
\path{input/bundle/verify_sic.py} & standalone verifier of decimal fiducial\\*[-2pt]
\multicolumn{2}{@{}l@{}}{\scriptsize\texttt{b2c0e1c1f6b7afddc092210cf825868a9d4cbaf92b584324a9ac0adb26501fe8}}\\[3pt]
\path{README.md} & instructions\\*[-2pt]
\multicolumn{2}{@{}l@{}}{\scriptsize\texttt{60bcd55695e4e394ed2f0088a7fb1bada17d49d3579189e5dcfc591ce281024b}}\\[3pt]
\path{review_notes.md} & internal review notes on scope and results\\*[-2pt]
\multicolumn{2}{@{}l@{}}{\scriptsize\texttt{ab18c38126fd2da3c58e7dc9f1c0e8e3e98dcfde463fe6dab901752876dfb7d8}}\\[3pt]
\path{worked_example_d5/export_exact.py} & program\\*[-2pt]
\multicolumn{2}{@{}l@{}}{\scriptsize\texttt{2c6f99fdf4181068787e9ecb787741bd79d8d434e12f4c6debd2161a51f6ad0a}}\\[3pt]
\path{worked_example_d5/forms.gp} & local dependency of the search driver\\*[-2pt]
\multicolumn{2}{@{}l@{}}{\scriptsize\texttt{5d8e084a0990057e56b1c9ccdc7d420dae8e4a6979cb7e8b7153cdb97a4aec9d}}\\[3pt]
\path{worked_example_d5/ghost.py} & local dependency of the search driver\\*[-2pt]
\multicolumn{2}{@{}l@{}}{\scriptsize\texttt{c2c8426f19707276154b51e173f9ad834551614f8f09ddcf96bd94a37076f67e}}\\[3pt]
\path{worked_example_d5/newton.py} & local dependency of the search driver\\*[-2pt]
\multicolumn{2}{@{}l@{}}{\scriptsize\texttt{3854af9c70578decd6f1972f9f038cd14ae170f42eaa96f0610a39f9cbad5acc}}\\[3pt]
\path{worked_example_d5/run_d5.sh} & optional search and reporting driver\\*[-2pt]
\multicolumn{2}{@{}l@{}}{\scriptsize\texttt{118710f6758522e0cc326616b4e6bac9903783b879b5aa24cc12bb12c87c15b6}}\\[3pt]
\path{worked_example_d5/seed.py} & local dependency of the search driver\\*[-2pt]
\multicolumn{2}{@{}l@{}}{\scriptsize\texttt{4158a2cf0bde43d791e07aceb48e1954f3448ebba4184a843bdee2f70d1fede5}}\\[3pt]
\path{worked_example_d5/setup.gp} & program\\*[-2pt]
\multicolumn{2}{@{}l@{}}{\scriptsize\texttt{787ab339117c19bfa3e655cefad81210990ef46b536be36ed3afeba68db07e78}}\\[3pt]
\path{worked_example_d5/stage1.py} & local dependency of the search driver\\*[-2pt]
\multicolumn{2}{@{}l@{}}{\scriptsize\texttt{9bb68161dad0adaf6f4d396bb5d4bed0b89a1b9f98003483a8a77b13378e5efe}}\\[3pt]
\path{worked_example_d5/stage2.gp} & local dependency of the search driver\\*[-2pt]
\multicolumn{2}{@{}l@{}}{\scriptsize\texttt{ade186dd840da941c1c3f441c4ed8ebd5abea81cfa67a94f5cc9414d04060c90}}\\[3pt]
\path{worked_example_d5/stage2.py} & local dependency of the search driver\\*[-2pt]
\multicolumn{2}{@{}l@{}}{\scriptsize\texttt{1637d47e186b99a23bb22ad8557acaf5526eca00920b4c0f1b07830317a29be3}}\\[3pt]
\path{worked_example_d5/stage3core.gp} & local dependency of the search driver\\*[-2pt]
\multicolumn{2}{@{}l@{}}{\scriptsize\texttt{fa3a8d8917c8116a36ea48261b792d2ff05fbd4d9f0c3b6bd249aabfee16ec6d}}\\[3pt]
\path{worked_example_d5/stage3.py} & local dependency of the search driver\\*[-2pt]
\multicolumn{2}{@{}l@{}}{\scriptsize\texttt{435ca4cc8e6126fa6c821edf9ad69e8b555dc8b6a3f5275d468da214670fc026}}\\[3pt]
\path{worked_example_d5/stage4.py} & program\\*[-2pt]
\multicolumn{2}{@{}l@{}}{\scriptsize\texttt{fda08452e65d78cba651673d2aedcd5c4535632706875215e0f416ce2ac1ec71}}\\[3pt]
\path{worked_example_d5/starkcmp2.py} & program\\*[-2pt]
\multicolumn{2}{@{}l@{}}{\scriptsize\texttt{3fc3be61014349efc762ecd112f9b397d410953919826daf691e130537fb46c4}}\\[3pt]
\path{worked_example_d5/stark.gp} & program\\*[-2pt]
\multicolumn{2}{@{}l@{}}{\scriptsize\texttt{9e991f4254c81e4eb94d4e9115864a71a187133065fa45e5109dd5934eb723b5}}\\[3pt]
\path{worked_example_d5/starksave.py} & program\\*[-2pt]
\multicolumn{2}{@{}l@{}}{\scriptsize\texttt{525f5573623dfae877a81a8f3a05bbfe35ea220ad119a467f612f4b15760e50b}}\\[3pt]
\path{worked_example_d5/verify_printed_certificate.py} & exact check of the printed certificate\\*[-2pt]
\multicolumn{2}{@{}l@{}}{\scriptsize\texttt{e080b49b7de90f929a9bcfa6e9cbc9a2c72f390615b6f2dd795c62e8ed028b77}}\\[3pt]
\path{worked_example_d5/verify_sic.py} & program\\*[-2pt]
\multicolumn{2}{@{}l@{}}{\scriptsize\texttt{b2c0e1c1f6b7afddc092210cf825868a9d4cbaf92b584324a9ac0adb26501fe8}}\\[3pt]
\path{worked_example_d5/worked_example_d5.json} & numbers used in figures\\*[-2pt]
\multicolumn{2}{@{}l@{}}{\scriptsize\texttt{93ac25f0356d2a580e47a94728a266da6bbcd69b8b2e193acd3b3214bd4a213e}}\\[3pt]
\path{worked_example_d5/worked_example_d5.log} & output log\\*[-2pt]
\multicolumn{2}{@{}l@{}}{\scriptsize\texttt{37ee2659d1275a783f485e926e01225a7501f8b345ffba146d7fcbc63985504b}}\\[3pt]
\path{worked_example_d5/worked_example_d5.py} & reports the numerical and modular trial\\*[-2pt]
\multicolumn{2}{@{}l@{}}{\scriptsize\texttt{f45d87de933a0fc1936b1e582521d85d8cde1a5ccd0089790016e6c631459e03}}\\[3pt]
\path{work/independent/arb_check.py} & Arb overlap check; helper (orbit)\\*[-2pt]
\multicolumn{2}{@{}l@{}}{\scriptsize\texttt{73eddc464c3d77211f8bc0a60a91c50cba41b288d15a28548d346a5bb722b4f3}}\\[3pt]
\path{work/independent/balls59.json} & Arb root boxes and overlap bound, $d=59$\\*[-2pt]
\multicolumn{2}{@{}l@{}}{\scriptsize\texttt{25623d5b531645ccdae733ec4cb2c4244601a3bbb462b845b477e64cff5a3c4e}}\\[3pt]
\path{work/independent/balls71.json} & Arb root boxes and overlap bound, $d=71$\\*[-2pt]
\multicolumn{2}{@{}l@{}}{\scriptsize\texttt{666ef0379a920ae816e025c7d84bfd76d12f4633dd808a9f64028d998ffb712c}}\\[3pt]
\path{work/independent/balls83.json} & Arb root boxes and overlap bound, $d=83$\\*[-2pt]
\multicolumn{2}{@{}l@{}}{\scriptsize\texttt{7f88001046634bda73eb0b76e5488d7f63d64e0084c07f32f349c7a219912e90}}\\[3pt]
\path{work/independent/balls89.json} & Arb root boxes and overlap bound, $d=89$\\*[-2pt]
\multicolumn{2}{@{}l@{}}{\scriptsize\texttt{7f01ef266b170012b2ca8b22dc809f12610454407636d6aebe1db0a5ac949c14}}\\[3pt]
\path{work/independent/classfield_check.log} & class-field identification run\\*[-2pt]
\multicolumn{2}{@{}l@{}}{\scriptsize\texttt{1fe4e313f815867cda116827684adbfe31e522329998ec6f3984385941315ee6}}\\[3pt]
\path{work/independent/classfield_check.py} & class-field identification (PARI)\\*[-2pt]
\multicolumn{2}{@{}l@{}}{\scriptsize\texttt{3deb0e2330c48241587f8ecaf02f1400e6edf93db76442e7648647ea4b0ac7d6}}\\[3pt]
\path{work/independent/cos59.json} & exact certificate, $d=59$\\*[-2pt]
\multicolumn{2}{@{}l@{}}{\scriptsize\texttt{ec9b8b590cdca4af50bd6a9d3f49206c00aa222feb863261f5b17e772198b4bc}}\\[3pt]
\path{work/independent/cos71.json} & exact certificate, $d=71$\\*[-2pt]
\multicolumn{2}{@{}l@{}}{\scriptsize\texttt{d8f76d59631a8f093ede912bd792b07adc97e4c617ceab0eebf68b08ab3df10a}}\\[3pt]
\path{work/independent/cos83.json} & exact certificate, $d=83$\\*[-2pt]
\multicolumn{2}{@{}l@{}}{\scriptsize\texttt{c9b9d76bcaea6b57d3a98426a14906e2fc00b763907706c34856aa9d9b9c6e89}}\\[3pt]
\path{work/independent/cos_recover.py} & search: coordinate recovery\\*[-2pt]
\multicolumn{2}{@{}l@{}}{\scriptsize\texttt{c0c94fda47ce7f99afad0bb3d5fcd1d15b44949cf44c43cad15cc453dd35a61a}}\\[3pt]
\path{work/independent/exact59.log} & exact-verifier run, $d=59$ (regenerated)\\*[-2pt]
\multicolumn{2}{@{}l@{}}{\scriptsize\texttt{6217b886954f4dd5bbfb92488a2e7a946139ddc20a4b7b624a42c53e5160a19d}}\\[3pt]
\path{work/independent/exact71.log} & exact-verifier run, $d=71$\\*[-2pt]
\multicolumn{2}{@{}l@{}}{\scriptsize\texttt{806dfbed33f2a96d741887adc427587b2872776a2368b340179fede5115cf994}}\\[3pt]
\path{work/independent/exact83.log} & exact-verifier run, $d=83$ (regenerated)\\*[-2pt]
\multicolumn{2}{@{}l@{}}{\scriptsize\texttt{100de1c210b0911654102118ecb2654b4d3a2dc01d3fb90239e7e851913267bc}}\\[3pt]
\path{work/independent/exact89.log} & exact-verifier run, $d=89$\\*[-2pt]
\multicolumn{2}{@{}l@{}}{\scriptsize\texttt{bf1a9d1c207219ceda9bddc1991c2eb0d2b40e2c0819e859da3bd955678ccb24}}\\[3pt]
\path{work/independent/exact89.py} & exact verifier, $d=89$\\*[-2pt]
\multicolumn{2}{@{}l@{}}{\scriptsize\texttt{a70b633e8d4b7af03d8854aa9a530706ba3e16d201da0b92637b5a7c4b1e833d}}\\[3pt]
\path{work/independent/exact_cos.py} & exact verifier, $d=59,71,83$\\*[-2pt]
\multicolumn{2}{@{}l@{}}{\scriptsize\texttt{34d2c51d02725dcc76386846ff510a533c4934487f04765e7ce33886584e3c92}}\\[3pt]
\path{work/independent/modular_probe.py} & helper: certificate loading\\*[-2pt]
\multicolumn{2}{@{}l@{}}{\scriptsize\texttt{ad3a38f54d158942d00d629c8c3145185b7fc43c48a41548ed83654ba65d8891}}\\[3pt]
\path{work/independent/original83.log} & original verifier run, $d=83$\\*[-2pt]
\multicolumn{2}{@{}l@{}}{\scriptsize\texttt{f6e09866fd08dc166bccb73ee51c6e159838850b94a6ef594c3882914e7dd2dc}}\\[3pt]
\path{work/independent/original89.log} & original verifier run, $d=89$\\*[-2pt]
\multicolumn{2}{@{}l@{}}{\scriptsize\texttt{3aa8cf06fbd3bee75bb1a7317de3f30002e0ab01de84cc9dca9332fef9fd9d4a}}\\[3pt]
\path{work/independent/padic_check.py} & helper: Hensel lifting\\*[-2pt]
\multicolumn{2}{@{}l@{}}{\scriptsize\texttt{88b2b06b33ebbfdddc8249db1ac46aa4391bba1e2569e718bb2859450358b332}}\\[3pt]
\path{work/independent/period89.json} & Gaussian-period maps, $d=89$\\*[-2pt]
\multicolumn{2}{@{}l@{}}{\scriptsize\texttt{43219f06b215e7d9f48cde41cfdf8995552fa64c83a74815fc785f84ad60dd8a}}\\[3pt]
\path{work/independent/period89.py} & helper: periods, $d=89$\\*[-2pt]
\multicolumn{2}{@{}l@{}}{\scriptsize\texttt{e4371c3625cb7b46550b5e4596eacd81667927617a429558e8d4bd64d8c4e19e}}\\[3pt]
\path{work/independent/period.py} & helper: interpolation\\*[-2pt]
\multicolumn{2}{@{}l@{}}{\scriptsize\texttt{a9e532f3f01e5b74eb6e358ea3c24310f95187c17da027990830b13f9b1d36a6}}\\[3pt]
\path{work/independent/tower89-full.json} & exact certificate, $d=89$\\*[-2pt]
\multicolumn{2}{@{}l@{}}{\scriptsize\texttt{1a9440c0f521009a77dff2b993b2a33e4efbdfab0f71cd6c70b0450593786391}}\\[3pt]
\path{work/independent/tower_match59.log} & tower/$R$ agreement run, $d=59$\\*[-2pt]
\multicolumn{2}{@{}l@{}}{\scriptsize\texttt{1e8f370a6ce57adfea260209d5dbdbae6d4258c785c92899780404028e48f22f}}\\[3pt]
\path{work/independent/tower_match71.log} & tower/$R$ agreement run, $d=71$\\*[-2pt]
\multicolumn{2}{@{}l@{}}{\scriptsize\texttt{4cc130aa9dafd002e5cc6b789a59a1dbdca26e7e0b47ecfbba0ff220b3ce6fb2}}\\[3pt]
\path{work/independent/tower_match83.log} & tower/$R$ agreement run, $d=83$\\*[-2pt]
\multicolumn{2}{@{}l@{}}{\scriptsize\texttt{36f0079798f5e34c924d13beb7f5a991311bc33042b70620236a4680fcb52660}}\\[3pt]
\path{work/independent/tower_match89.log} & tower/$R$ agreement run, $d=89$\\*[-2pt]
\multicolumn{2}{@{}l@{}}{\scriptsize\texttt{911f2142bb296de233b985322f3ce71db789b2f88bab6cbdddf3a4d6165de201}}\\[3pt]
\path{work/independent/tower_match89.py} & same, $d=89$\\*[-2pt]
\multicolumn{2}{@{}l@{}}{\scriptsize\texttt{b57026b12299707d844ce4e7ddfb5d2b46a1197a573107acb221aea4295c7764}}\\[3pt]
\path{work/independent/tower_match.py} & program\\*[-2pt]
\multicolumn{2}{@{}l@{}}{\scriptsize\texttt{f49b917623365bef92de058275e26244051c0b03e6cb0a8099971fa85ad1d8ef}}\\[3pt]
\path{work/independent/tower_recover.py} & search: tower recovery\\*[-2pt]
\multicolumn{2}{@{}l@{}}{\scriptsize\texttt{55a5fcdd726d9a431d1322aacc26b2f1668f026da01e88bdf5164f3529809f24}}\\[3pt]
\bottomrule\end{longtable}}

\end{document}